\PassOptionsToPackage{hypertexnames=false}{hyperref}
\documentclass[pdflatex,sn-mathphys-ay]{sn-jnl}

\usepackage{mathtools,amssymb,amsthm,physics}
\usepackage{graphicx,enumerate,prettyref}
\usepackage{algorithm,algorithmic}

\theoremstyle{thmstyleone}
\newtheorem{theorem}{Theorem}[section]
\newtheorem{lemma}[theorem]{Lemma}
\newtheorem{corollary}[theorem]{Corollary}
\newtheorem{proposition}[theorem]{Proposition}
\theoremstyle{thmstylethree}
\newtheorem{definition}[theorem]{Definition}
\newtheorem*{remark}{Remark}

\newrefformat{algorithm}{Algorithm~\textup{\ref{#1}}}
\newrefformat{eq}{\textup{(\ref{#1})}}
\newrefformat{lem}{Lemma~\textup{\ref{#1}}}
\newrefformat{thm}{Theorem~\textup{\ref{#1}}}
\newrefformat{prop}{Proposition~\textup{\ref{#1}}}
\newrefformat{sec}{Section~\textup{\ref{#1}}}
\newcommand{\R}{\mathbb{R}}

\newcommand{\E}{\mathbb{E}}
\newcommand{\caB}{\mathcal{B}}
\newcommand{\caL}{\mathcal{L}}

\newcommand{\xk}[1]{\left(#1\right)}
\newcommand{\dk}[1]{\left\{#1\right\}}
\providecommand{\cref}{\prettyref}

\DeclareFontFamily{U}{mathx}{}
\DeclareFontShape{U}{mathx}{m}{n}{<-> mathx10}{}
\DeclareSymbolFont{mathx}{U}{mathx}{m}{n}
\DeclareMathAccent{\widehat}{0}{mathx}{"70}
\DeclareMathAccent{\widecheck}{0}{mathx}{"71}

\newcommand{\CubicExampleRMSE}{0.7669}
\newcommand{\CubicExampleRank}{21}

\newcommand{\CoupledExampleRMSE}{0.7751}
\newcommand{\CoupledExampleRank}{37}

\newcommand{\PaperTitle}{Tensor-Train Rank Bounds for Densities in the Yau--Yau Filter}
\hypersetup{bookmarksdepth=3,pdftitle={\PaperTitle}}
\begin{document}

\title{\PaperTitle}

\author[1]{\fnm{Weiye} \sur{Gan}}\email{gwy22@mails.tsinghua.edu.cn}
\author*[2,3]{\fnm{Zuoqiang} \sur{Shi}}\email{zqshi@tsinghua.edu.cn}
\author*[4,5]{\fnm{Zhiwen} \sur{Zhang}}\email{zhangzw@hku.hk}

\affil[1]{\orgdiv{Department of Mathematical Sciences}, \orgname{Tsinghua University}, \orgaddress{\city{Beijing}, \country{China}}}
\affil[2]{\orgdiv{Yau Mathematical Sciences Center}, \orgname{Tsinghua University}, \orgaddress{\city{Beijing}, \country{China}}}
\affil[3]{\orgname{Yanqi Lake Beijing Institute of Mathematical Sciences and Applications}, \orgaddress{\city{Beijing}, \country{China}}}
\affil[4]{\orgdiv{Department of Mathematics}, \orgname{The University of Hong Kong}, \orgaddress{\city{Hong Kong}, \country{China}}}
\affil[5]{\orgdiv{Materials Innovation Institute for Life Sciences and Energy (MILES)}, \orgname{HKU-SIRI}, \orgaddress{\city{Shenzhen}, \country{China}}}

\abstract{Grid-based representations of the unnormalized density in the Yau-Yau filter suffer from the curse of dimensionality when stored directly. We derive a priori upper bounds on the quantized tensor-train (QTT)
ranks needed to approximate these filtering densities to prescribed accuracy, both in the Sobolev norm and in mean-square error on fixed grid.
Under suitable assumptions on the gradient drift, observation function, and
initial density, forward Kolmogorov propagation and observation updates
preserve spectral Barron regularity. We bound the Barron norm of densities at
each observation time in terms of the norm of the initial density and the sum of the norms of the observation
increments. Since every cosine ridge function has QTT rank at most two on any quantized grid, shallow cosine network approximations yield QTT rank bounds for functions in the Barron space. The Fourier sampling
also gives a QTT rank bound on fixed grids. Numerical experiments illustrate how
the peak QTT rank varies with the state dimension at a fixed compression
tolerance.}


\maketitle

\section{Introduction}
  Filtering concerns the estimation of a state process from a history of noisy
observations. In many applications, we seek the full conditional density
as well as a point estimate of the state.
In the continuous-time linear--Gaussian setting, the Kalman--Bucy filter
propagates the conditional mean and covariance, which determine the
conditional distribution \citep{kalman1961new}. For general nonlinear models,
however, filtering is infinite-dimensional, and the unnormalized conditional
density is governed by the Duncan--Mortensen--Zakai (DMZ) equation
\citep{zakai1969optimal,pardoux1980stochastic,bain2009fundamentals}.

The Yau--Yau filter provides an offline--online framework for solving this
density evolution problem
\citep{yau2000real,yau2008real}.  After pathwise exponential
transformations and a piecewise freezing of the observations, its propagation
step is reduced to a deterministic forward Kolmogorov equation (FKE) whose
coefficients do not depend on the realized observation path.  The FKE solution
operator can therefore be prepared offline, while the online stage alternates
between an observation-dependent exponential multiplication and FKE
propagation. Subsequent work has developed extensions and numerical implementations
of the Yau--Yau filter \citep{luo2013complete,luo2013hermite,yueh2014efficient,wang2020proper,
sun2023correlated,chen2025uniform,hu2025novel,sun2025mckean,
sun2025recurrent,yau2025improved}.

For grid-based numerical solution of the FKE, however, the central obstacle is
the curse of dimensionality.  If each of the $d$ state
variables is represented by $N$ grid points, then the discretized density has
$N^d$ entries. The costs of storing the propagator and applying it repeatedly
also grow exponentially with $d$. Low-rank tensor formats provide a possible
route around this bottleneck
\citep{kolda2009tensor,grasedyck2013survey}.  In the tensor-train (TT) format, a
$d$-way tensor is represented by a contracted product of three-way cores
\citep{oseledets2011tensor}.  If every mode has size $N$ and all TT ranks are
bounded by $r$, its storage is reduced from $N^d$ to
$\mathcal{O}(dNr^2)$.  When $N=2^L$, the quantized tensor-train (QTT) format
further folds each spatial mode into $L$ binary modes and, provided that the
QTT ranks remain moderate, reduces storage to $\mathcal{O}(dLr^2)$.  TT/QTT
methods and structured low-rank operators have been successfully developed for
high-dimensional PDEs, including parabolic and Fokker--Planck equations
\citep{khoromskij2011d,kazeev2012lowrank,dolgov2012fast}.  These savings,
however, are conditional: TT/QTT mitigates the curse of dimensionality only
when the ranks required at the target accuracy are controlled.

The closest precursor to the present work is the TT/QTT Yau--Yau algorithm of
Li, Wang, Yau, and Zhang \citeyearpar{li2023solving}.  That method discretizes the FKE
by finite differences, compresses the resulting functions and operators in
TT/QTT form during the offline stage, and performs the observation updates and
FKE propagation in TT/QTT form online.  Its numerical experiments demonstrate
the practical promise of this strategy for problems with up to six state
dimensions. The complexity estimates assume bounded QTT ranks. We ask
how to bound the ranks needed to approximate the unnormalized density at
each observation time to a prescribed accuracy.

More generally, spectral constructions and smoothness estimates yield
tensor approximation bounds for multivariate functions
\citep{bigoni2016spectral,griebel2023analysis}. For Gaussian densities,
the structure of the precision matrix can also be used to bound TT ranks
\citep{rohrbach2022rank}.
For the Yau--Yau filter, applying such estimates at successive observation
times requires quantitative control of the regularity of the density through
both FKE propagation and the multiplicative observation update.

We use spectral Barron spaces to track this regularity \citep{lu2021priori,chen2023regularity}. The Barron norm controls how many neurons suffice for a
given accuracy.
\citet{barron1993universal} bounded the error of
shallow sigmoidal networks in terms of the first absolute moment of the
Fourier transform. For shallow cosine networks, \citet{siegel2022high}
derived approximation rates in Sobolev norms under weighted Fourier
integrability conditions. These rates translate directly into QTT-rank
bounds. Since each ridge function $\cos(w\cdot x+b)$ has QTT rank at most
two on every quantized grid, a cosine network of width $n$ has QTT rank
at most $2n$.

Our contributions
are threefold. First, we derive explicit propagation
estimates of the Barron norm for the transformed FKE with polynomial and exponential
Fourier weights (\cref{prop:norm_estimate}). For polynomial weights, we
also prove a time-integrated gain of two spatial derivatives, from initial
data in $\caB^s$ to a solution in $L^1(0,T;\caB^{s+2})$
(\cref{thm:regularity_barron}).
Second, we combine the propagation estimates with a bound for the
exponential observation update to control the spectral Barron norm of
the unnormalized density at each observation time
(\cref{thm:Yau_Yau_Barron}). On a fixed partition, the resulting bound
depends on the Barron norm of the initial density and the observation path through the sum of the Euclidean norms
of its increments.
Third, we use this pathwise estimate to derive QTT-rank bounds for
Sobolev approximation of the density (Corollary~\ref{cor:Yau_Yau_QTT_rank})
and for tensor-train singular value decomposition (TT-SVD) of its samples
on a fixed grid. Sobolev embedding gives the latter guarantee for orders
$k>d/2$ (Corollary~\ref{cor:sampled-qtt}). Direct Fourier sampling removes
this restriction and yields a rank bound quadratic in the inverse of the
prescribed root-mean-square error even for $s=0$
(Corollary~\ref{cor:fourier-grid}).

\cref{sec:preliminary} introduces the filtering and approximation tools.
\cref{sec:result} states the pathwise norm estimate and derives the rank
bounds. We prove the propagation estimates in \cref{sec:regularity} and
complete the proof of \cref{thm:Yau_Yau_Barron} in \cref{sec:QTT_rank}.
\cref{sec:numerical} presents the experiments, and \cref{sec:conclusion}
discusses the scope and limitations of the results.
  
\section{Preliminaries}
  \label{sec:preliminary}
This section collects the filtering, tensor-train, and spectral Barron tools used in the analysis. We begin with the Yau--Yau filter.
\subsection{Yau--Yau Filter}
In this article, we consider the following nonlinear filtering (NLF) problem:
\begin{equation}
    \label{eq:NLF}
    \left\{\begin{array}{l}
         dx_t=f(x_t,t)dt+ dv_t,  \\
         dy_t=h(x_t,t)dt +dw_t,
    \end{array}\right.
\end{equation}
where $x_t\in\R^d$ is the state vector at time $t$, $y_t\in\R^m$ is the observation vector with $y_0=0$, and $v_t$ and $w_t$ are Gaussian noises with covariance matrices $\E[dv_tdv_t^T]=Q(t)dt$ and $\E[dw_tdw_t^T]=S(t)dt$.

The initial state $x_0$ and the driving Brownian motions $v$ and $w$ are mutually independent. The unnormalized density of $x_t$, denoted by $\sigma(x,t)$, satisfies the
Duncan--Mortensen--Zakai (DMZ) equation
\citep{zakai1969optimal,pardoux1980stochastic,bain2009fundamentals}:
\begin{equation*}
\left\{\begin{array}{l}
     d\sigma(x,t)=\caL\sigma(x,t)dt+\sigma(x,t)h^T(x,t)S^{-1}dy_t,\\
     \sigma(x,0)=\sigma_0(x),
\end{array}\right.
\end{equation*}
where $\sigma_0$ is the density of $x_0$ and 
\begin{equation*}
    \caL(\cdot)\coloneqq\frac{1}{2}\sum_{i,j=1}^d\frac{\partial^2}{\partial x_i\partial x_j}\xk{Q_{ij}\cdot}-\sum_{i=1}^d\frac{\partial\xk{f_i\cdot}}{\partial x_i}.
\end{equation*}

The Yau--Yau filter transforms the DMZ equation into a PDE suitable
for pathwise computation \citep{yau2000real,yau2008real}. For the
time-dependent coefficients in \eqref{eq:NLF}, we follow
\citet{luo2013complete}.
The key step is the invertible exponential transformation
\begin{equation*}
    \sigma(x,t)=\exp\xk{h^T(x,t)S^{-1}(t)y_t}u(x,t).
\end{equation*}
For each observation path, $u(x,t)$ then satisfies a deterministic PDE
known as the pathwise robust DMZ equation,
\begin{equation*}
\left\{\begin{array}{l}
     \frac{\partial}{\partial t}u(x,t)+\frac{\partial}{\partial t}(h^TS^{-1})y_tu(x,t)\\
     =\exp\xk{-h^T(x,t)S^{-1}(t)y_t}(\caL-\frac{1}{2}h^TS^{-1}h)\xk{\exp\xk{h^T(x,t)S^{-1}(t)y_t}u(x,t)},\\
     u(x,0)=\sigma_0(x).
\end{array}\right.
\end{equation*}

\begin{remark}[Boundedness and spatial truncation]
The spectral Barron assumptions in \cref{sec:result} imply that the
observation function $h$ is bounded on $\R^d$. In practice, the
Yau--Yau filter is often implemented on a bounded domain. For the
robust DMZ equation on a ball $B_R$ with homogeneous Dirichlet data,
\citet[Theorem~B, Eq.~(1.11)]{yau2008real} show under their hypotheses
that the $L^1$ truncation error on $B_{R/2}$ at a fixed final time
decays exponentially in $R$.

The observation functions in \cref{sec:numerical} are unbounded on
$\R^d$, so our whole-space rank estimates do not apply to these models.
Their use in the experiments is nevertheless consistent with the
boundedness assumption in \cref{sec:result}. That assumption concerns
the whole-space analysis, whereas the discretized filter evaluates $h$
only on the truncated domain, where both functions are bounded.
\end{remark}

In the time-discrete implementation of the Yau--Yau filter
\citep{yau2008real,li2023solving}, assume that the observation times
$0=t_0<t_1<\dots<t_{N_t}=T$ are given. On each interval
$t_{j-1}\leq t<t_j$, the stochastic coefficient $y_t$ is frozen at
$y_{t_{j-1}}$, and one applies the exponential transformation
\begin{equation*}
    \tilde{u}_j(x,t)=\exp\xk{h^T(x,t)S^{-1}(t)y_{t_{j-1}}}u(x,t).
\end{equation*}
Then $\tilde{u}_j$ satisfies the FKE
\begin{equation}
    \label{eq:FKE_origin}
    \frac{\partial \tilde{u}_j}{\partial t}=\xk{\caL -\frac{1}{2}h^TS^{-1}h} \tilde{u}_j.
\end{equation}
Note that \cref{eq:FKE_origin} does not depend on the observation path $y_t$. In the offline stage, one can construct a solution operator $\mathcal{T}$ such that $\mathcal{T}\xk{u_0(x),t,\Delta t}=u(x,t+\Delta t)$, where $u$ solves \cref{eq:FKE_origin} with initial condition $u_0$ at time $t$. In the online stage, $\mathcal{T}$ can be used to obtain the estimate $\tilde{u}_j$ after the latest observation $y_{t_j}$ is received.
Write $u_j^-$ for the density at the end of propagation over $[t_{j-1},t_j]$
and $u_j^+$ for its value immediately after the observation update. In the
rank estimates below, $\tilde u_j$ denotes $u_j^+$. Algorithm~\ref{algorithm:on_line_Yau_Yau}
summarizes the online recursion.
\begin{algorithm}[H]
    \caption{Online stage of the Yau--Yau filter}\label{algorithm:on_line_Yau_Yau}
    \begin{algorithmic}[1]
        \REQUIRE Initial density $\sigma_0$, FKE propagator $\mathcal T$, observations $\{y_{t_j}\}_{j=0}^{N_t}$
        \ENSURE Updated densities $\{u_j^+\}_{j=0}^{N_t}$
        \STATE $u_0^+=\sigma_0$
        \FOR{$j=1,\ldots,N_t$}
            \STATE $u_j^-=\mathcal T(u_{j-1}^+,t_{j-1},t_j-t_{j-1})$
            \STATE Receive $y_{t_j}$ and set $\Delta y_{j-1}=y_{t_j}-y_{t_{j-1}}$
            \STATE $u_j^+(x)=\exp\!\big(h(x,t_j)^T S(t_j)^{-1}\Delta y_{j-1}\big)\,u_j^-(x)$
        \ENDFOR
    \end{algorithmic}
\end{algorithm}

\subsection{Tensor train}
The tensor-train (TT) decomposition represents a high-dimensional tensor
as a chain of smaller core tensors~\citep{oseledets2011tensor}.
For $A\in\R^{n_1\times\cdots\times n_D}$ with $D\ge2$ and TT-rank
bounds $\boldsymbol{r}=(r_1,\ldots,r_{D-1})$, a best approximation
$A_{\mathrm{best}}$ in the Frobenius norm exists among tensors with
TT ranks bounded by $\boldsymbol{r}$ \citep[Corollary~2.4]{oseledets2011tensor}.
The tensor $B$ returned by TT-SVD with these bounds satisfies
\begin{equation}
    \label{eq:TT_SVD_quasi_optimality}
    \norm{A-B}_F\leq\sqrt{D-1}\,\norm{A-A_{\mathrm{best}}}_F.
\end{equation}
Thus, to guarantee a TT-SVD error of at most $\eta$, it suffices to exhibit
an approximation within the rank bounds and with Frobenius error at most
$\eta/\sqrt{D-1}$. For QTT, $D$ counts the modes of the quantized
tensor~\citep{khoromskij2011d}.

\begin{definition}[QTT rank of sampled functions]\label{def:qtt-grid}
In each coordinate choose $N=2^L$ equally spaced nodes
$x_{q,i}=a_q+\delta_q i$, $0\le i<N$, with $\delta_q>0$.
Set $D=dL$ and use the binary expansion
$i_q=\sum_{\ell=1}^L 2^{\ell-1}j_{(q-1)L+\ell}$, where
$j_1,\ldots,j_D\in\{0,1\}$. Define
$A(j_1,\ldots,j_D)=f(x_{1,i_1},\ldots,x_{d,i_d})$.
For $1\le p<D$, the unfolding $A^{(p)}$ has row index
$I=(j_1,\ldots,j_p)$ and column index $J=(j_{p+1},\ldots,j_D)$.
Its matrix rank is the $p$th QTT rank. We write
$\operatorname{rank}_{\rm QTT}(f)\le r$ if all these ranks are at most
$r$ on every such grid in the domain of $f$.
\end{definition}

The next lemma extends the univariate trigonometric rank bound of
\citet{khoromskij2011d} to arbitrary dimension and phase.
\begin{lemma}\label{lem:QTT_rank_cos}
For $w\in\R^d$ and $b\in\R$, the function $f(x)=\cos(w\cdot x+b)$
satisfies $\operatorname{rank}_{\rm QTT}(f)\le 2$.
\end{lemma}
\begin{proof}
Substituting the expansion of $i_q$ from Definition~\ref{def:qtt-grid} gives
\[
 b+\sum_{q=1}^d w_q(a_q+\delta_q i_q)
 =\theta_0+\sum_{k=1}^D\theta_k j_k,
\]
where $\theta_0=b+\sum_{q=1}^d w_q a_q$ and
$\theta_{(q-1)L+\ell}=w_q\delta_q 2^{\ell-1}$.
For each unfolding $A^{(p)}$, separate the row and column contributions
\[
 \alpha_I=\theta_0+\sum_{k=1}^p\theta_k j_k,
 \qquad
 \beta_J=\sum_{k=p+1}^D\theta_k j_k .
\]
The cosine addition formula gives
\[
 A^{(p)}_{I,J}=\cos(\alpha_I+\beta_J)
 =\cos\alpha_I\cos\beta_J-\sin\alpha_I\sin\beta_J .
\]
Thus every column of $A^{(p)}$ lies in the span of the two vectors
$(\cos\alpha_I)_I$ and $(\sin\alpha_I)_I$. Hence
$\operatorname{rank} A^{(p)}\le2$ for every $p$, as claimed.
\end{proof}

\begin{theorem}\label{thm:cosine_network_QTT_rank}
A width-$m$ network $f(x)=\sum_{p=1}^m a_p\cos(w_p\cdot x+b_p)$
with real parameters satisfies $\operatorname{rank}_{\rm QTT}(f)\le 2m$.
\end{theorem}
\begin{proof}
Apply \cref{lem:QTT_rank_cos} and rank subadditivity to each unfolding.
\end{proof}

\subsection{Barron space}
\begin{definition}[Fourier transform]
    Let $f$ be a function in $L^1(\R^d)$. We define the Fourier transform of $f$ as
    \begin{equation*}
        \widehat{f}(\xi)=\int_{\R^d}e^{-2\pi i \xi\cdot x}f(x)dx.
    \end{equation*}
    The inverse transform is defined as
    \begin{equation*}
        \widecheck{f}(x)=\int_{\R^d}e^{2\pi i x\cdot \xi}f(\xi)d\xi.
    \end{equation*}
\end{definition}

\begin{samepage}
\begin{definition}[spectral Barron space]
    Let $s\ge0$. The spectral Barron space is
    \[
        \caB^s(\R^d)=
        \left\{\widecheck g\,\middle|\,
        \int_{\R^d}(1+|\xi|)^s|g(\xi)|\,d\xi<\infty\right\}.
    \]
    For $f=\widecheck g\in\caB^s(\R^d)$, we define its norm by
    \[
        \|f\|_{\caB^s(\R^d)}
        =\int_{\R^d}(1+|\xi|)^s|g(\xi)|\,d\xi .
    \]
\end{definition}
\end{samepage}
$\caB^s(\R^d)$ is a Banach space because weighted $L^1$ spaces are complete. The following regularity property also holds for functions in the spectral Barron space.
\begin{lemma}
    \label{lem:regularity_Barron}
    Let $s\ge0$ and let $k$ be a nonnegative integer with $k\le s$.
    Every $f\in\caB^s(\R^d)$ belongs to $C^k(\R^d)$.
    For each $\alpha\in\mathbb N_0^d$ with $|\alpha|_1\le k$, we have
    \begin{equation*}
        \norm{D^\alpha f}_{L^\infty(\R^d)}\leq(2\pi)^{\abs{\alpha}_1}\norm{f}_{\caB^s(\R^d)},
        \qquad
        \lim_{\abs{x}\rightarrow\infty}\abs{D^\alpha f(x)}=0.
    \end{equation*}
\end{lemma}
\begin{proof}
    If $f\in\caB^s(\R^d)$, there exists $g\in L^1(\R^d)$ such that $f=\widecheck{g}$. For any $\alpha\in\mathbb{N}_0^d$ satisfying $\abs{\alpha}_1\leq k$, 
    \begin{equation*}
        \abs{D_x^\alpha e^{2\pi i x\cdot \xi}g(\xi)}=(2\pi)^{\abs{\alpha}_1}\abs{\xi^\alpha g(\xi)}\in L^1(\R^d)
    \end{equation*}
    for all $x$. Therefore, 
    \begin{equation*}
        D^\alpha f = \int_{\R^d}D_x^\alpha e^{2\pi i x\cdot \xi}g(\xi)d\xi = \widecheck{(2\pi i\xi)^\alpha g(\xi)}.
    \end{equation*}
    Thus $D^\alpha f$ is the inverse Fourier transform of an $L^1(\R^d)$
    function. By the properties of the Fourier transform, $D^\alpha f\in C(\R^d)$ and
    \begin{equation*}
        \norm{D^\alpha f}_{L^\infty(\R^d)}
        \leq(2\pi)^{\abs{\alpha}_1}\norm{\xi^\alpha g(\xi)}_{L^1(\R^d)}
        \leq (2\pi)^{\abs{\alpha}_1}\norm{f}_{\caB^s(\R^d)}.
    \end{equation*}
    Moreover, $\lim_{\abs{x}\rightarrow\infty}\abs{D^\alpha f(x)}=0$.
\end{proof}

For $f\in\caB^s(\R^d)$ we write $\widehat f$ for the unique
$g\in L^1(\R^d)$ with $f=\widecheck g$. When $f\in L^1(\R^d)$,
Fourier inversion identifies $g$ with the usual Fourier transform of $f$.
In either case,
\[
    \norm{f}_{\caB^s(\R^d)}
    =\int_{\R^d}(1+|\xi|)^s|\widehat f(\xi)|\,d\xi .
\]

In the next two propositions, we use the approximation results of
\citet{siegel2022high} on $\Omega=[0,1]^d$. They define each Barron
norm on $\Omega$ as the infimum of the corresponding whole-space norm
over all integrable extensions to $\R^d$.
For either weight, the given function $f$ is itself such an extension
of $f|_\Omega$, so its whole-space norm bounds the corresponding
norm on $\Omega$.

\citet{siegel2022high} approximate $f$ by finite sums of complex
exponentials of the form $\sum_{p=1}^n a_p e^{2\pi i\theta_p\cdot x}$.
For real-valued $f$, taking the real part of such a sum does not
increase the $H^m(\Omega)$ error. Each nonzero term gives
one cosine ridge function,
\[
    \operatorname{Re}(a e^{2\pi i\theta\cdot x})
    =|a|\cos(2\pi\theta\cdot x+\arg a).
\]
Thus the conversion preserves both the width and the coefficient
$\ell^1$ bound.
\begin{proposition}[Adapted from Theorem 1 in~\citet{siegel2022high}]
\label{prop:nn_to_barron1}
    Let $0\le m\le s$ and let $f\in\caB^s(\R^d)\cap L^1(\R^d)$ be real-valued.
    For every positive integer $n$, there exists a cosine network
    \begin{equation*}
        f_n(x)=\sum_{p=1}^na_p\cos(w_p\cdot x+b_p),
        \qquad \sum_{p=1}^n|a_p|\le C_1\norm{f}_{\caB^s(\R^d)},
    \end{equation*}
    such that
    \begin{equation*}
        \norm{f-f_n}_{H^m(\Omega)}\leq C_2\norm{f}_{\caB^s(\R^d)}n^{-\frac{1}{2}-\frac{s-m}{d}},
    \end{equation*}
    where $C_1,C_2>0$ depend only on $d,m,s$.
\end{proposition}
For $0<\beta<1$ and $c>0$, the stretched exponential weight gives a faster
approximation rate. Define
\begin{equation}
\label{eq:Barron_space_exp}
    \caB_{\beta,c}(\R^d)\coloneqq\dk{\widecheck{f}\bigg|\int_{\R^d}e^{c\abs{\xi}^\beta}\abs{f(\xi)}d\xi<\infty}.
\end{equation}
We equip this space with the norm given by the integral in
\eqref{eq:Barron_space_exp}.
\begin{proposition}[Adapted from Theorem 2 in~\citet{siegel2022high}]
\label{prop:nn_to_barron2}
    Let $0<\beta<1$, $c>0$, $m\ge0$, and let
    $f\in\caB_{\beta,c}(\R^d)\cap L^1(\R^d)$ be real-valued.
    For every positive integer $n$, there exists a cosine network
    \begin{equation*}
        f_n(x)=\sum_{p=1}^na_p\cos(w_p\cdot x+b_p),
        \qquad \sum_{p=1}^n|a_p|\le C_1\norm{f}_{\caB_{\beta,c}(\R^d)},
    \end{equation*}
    such that
    \begin{equation*}
        \norm{f-f_n}_{H^m(\Omega)}\leq C_2\norm{f}_{\caB_{\beta,c}(\R^d)}e^{-c'n^{\beta/d}},
    \end{equation*}
    where $C_1,C_2,c'>0$ depend only on $d,m,\beta,c$.
\end{proposition}

\section{Main Results}
  \label{sec:result}
In \eqref{eq:NLF}, assume that $v_t$ is standard Brownian motion and
that $f$, $h$, and $S$ are independent of $t$. Let $S$ be symmetric
positive definite and $f=\nabla F$ with $F\in C^2(\R^d)$.
Fix $s\ge0$ and assume that there exist
$\alpha>0$ and $W\in\caB^{s+1}(\R^d)$ such that
\begin{equation}
\label{eq:assumption1}
    \frac{1}{2}\xk{\Delta F+\abs{\nabla F}^2+h^TS^{-1}h}=\alpha +W.
\end{equation}
We treat both spectral Barron spaces using either of the Fourier weights
\begin{equation}
    \label{eq:barron_space_general}
    \phi(\xi)=(1+|\xi|)^s,\quad s\ge0,
    \qquad\text{or}\qquad
    \phi(\xi)=e^{c|\xi|^\beta},\quad c>0,\quad 0<\beta<1.
\end{equation}
For either choice, write
\[
    \caB^\phi(\R^d)\coloneqq
      \left\{\widecheck g \,\middle|\, g\in L^1(\R^d,\phi(\xi)\,d\xi)\right\},
    \qquad
    \|f\|_{\caB^\phi(\R^d)}\coloneqq
      \int_{\R^d}\phi(\xi)|\widehat f(\xi)|\,d\xi .
\]
Here $\widehat f$ is the unique $L^1$ Fourier density $g$ with
$f=\widecheck g$, even when $f\notin L^1(\R^d)$.

Let $P_\tau^V g$ denote the solution of \eqref{eq:FKE} at time $\tau$
with initial value $g$ and potential $V=\alpha+W$, as given by
\cref{thm:regularity_barron}. In \cref{algorithm:on_line_Yau_Yau}
we use the whole-space propagator
\[
    \mathcal T(e^F g,t,\tau)=e^F P_\tau^V g,
    \qquad g\in\caB^s(\R^d),\quad 0\le t\le t+\tau\le T .
\]
The conjugation in \cref{sec:regularity} shows that this solves
\eqref{eq:FKE_origin} with initial value $e^F g$ at time $t$.

Fix a partition $0=t_0<\cdots<t_{N_t}=T$. For the updated densities
$\tilde u_j=u_j^+$, define
\begin{equation*}
    \tilde{v}_j\coloneqq e^{-F}\tilde{u}_j,
    \qquad
    g_0\coloneqq e^{-F}\sigma_0.
\end{equation*}
The observation update commutes with multiplication by $e^{-F}$.
\begin{theorem}
\label{thm:Yau_Yau_Barron}
    Suppose that \eqref{eq:assumption1} holds with $\alpha>0$ and
    $W\in\caB^{s+1}(\R^d)$, and that $g_0=e^{-F}\sigma_0\in\caB^s(\R^d)$.
    Write $S^{-1}h=\alpha'+\tilde h$ with a constant vector
    $\alpha'\in\R^m$. For one of the weights in
    \eqref{eq:barron_space_general}, assume that $W$, $g_0$, and each
    component $\tilde h_i$ $(1\le i\le m)$ belong to $\caB^\phi(\R^d)$
    and that $e^F\in\caB^\phi(\R^d)\cap L^1(\R^d)$.
    Then the updated densities in \cref{algorithm:on_line_Yau_Yau} belong to
    $\caB^\phi(\R^d)\cap L^1(\R^d)$ and satisfy
    \begin{equation*}
        \norm{\tilde{u}_j}_{\caB^\phi(\R^d)}\leq
        \norm{e^F}_{\caB^\phi(\R^d)}
        \exp\xk{C_1t_j+C_2\sum_{p=0}^{j-1}\norm{y_{t_{p+1}}-y_{t_p}}_2}
        \norm{g_0}_{\caB^\phi(\R^d)},
    \end{equation*}
    where $C_1=\norm{W}_{\caB^\phi(\R^d)}-\alpha$ and $C_2=\norm{\alpha'}_2+\dk{\sum_{j=1}^m\norm{\tilde{h}_j}^2_{\caB^{\phi}(\R^d)}}^\frac{1}{2}$.
\end{theorem}

The estimate is pathwise on the chosen partition. Its dependence on the
observations is through the sum of increment magnitudes, which can grow
under refinement even at fixed $T$. The norm estimate controls the
network-approximation constants at every observation time. Combining it with the results of the preceding section gives the corresponding prescribed-accuracy rank bounds.
\begin{corollary}[QTT-rank bounds at a prescribed accuracy]
\label{cor:Yau_Yau_QTT_rank}
    Suppose that the assumptions in \cref{thm:Yau_Yau_Barron} hold.
    Let $\Omega=[0,1]^d$ and define
    \begin{equation}
    \label{eq:Yau_Yau_Barron_bound}
        \Gamma_j\coloneqq
        \norm{e^F}_{\caB^\phi(\R^d)}
        \exp\xk{C_1t_j+C_2\sum_{p=0}^{j-1}\norm{y_{t_{p+1}}-y_{t_p}}_2}
        \norm{g_0}_{\caB^\phi(\R^d)},
    \end{equation}
    where $C_1$ and $C_2$ are defined as in \cref{thm:Yau_Yau_Barron}. Then, for every $\varepsilon>0$, the following estimates hold.
    \begin{enumerate}[(i)]
        \item Suppose that $\phi(\xi)=(1+\abs{\xi})^s$, and let $k$ be
        a nonnegative integer with $k\le s$. For some constant
        $C_{\mathrm{alg}}=C_{\mathrm{alg}}(d,k,s)>0$, there exists a
        shallow cosine network $\tilde{u}_{j,\varepsilon}$ such that
        \begin{equation*}
            \norm{\tilde{u}_j-\tilde{u}_{j,\varepsilon}}_{H^k(\Omega)}\leq\varepsilon
        \end{equation*}
        and
        \begin{equation}
        \label{eq:Yau_Yau_QTT_rank_algebraic}
            rank_{QTT}(\tilde{u}_{j,\varepsilon})
            \leq 2\left\lceil
            \xk{\frac{C_{\mathrm{alg}}\Gamma_j}{\varepsilon}}^{\frac{2d}{d+2(s-k)}}
            \right\rceil.
        \end{equation}

        \item Suppose that $\phi(\xi)=e^{c\abs{\xi}^\beta}$ for some
        $c>0$ and $0<\beta<1$, and let $k$ be any nonnegative integer.
        For some positive constants $C_{\mathrm{exp}}$ and $c'$ depending
        only on $d,k,\beta,c$, there exists a shallow cosine network
        $\tilde{u}_{j,\varepsilon}$ such that
        \begin{equation*}
            \norm{\tilde{u}_j-\tilde{u}_{j,\varepsilon}}_{H^k(\Omega)}\leq\varepsilon
        \end{equation*}
        and
        \begin{equation}
        \label{eq:Yau_Yau_QTT_rank_exponential}
            rank_{QTT}(\tilde{u}_{j,\varepsilon})
            \leq 2\max\dk{1,
            \left\lceil
            \xk{\frac{1}{c'}\log_+\xk{\frac{C_{\mathrm{exp}}\Gamma_j}{\varepsilon}}}^{\frac{d}{\beta}}
            \right\rceil},
        \end{equation}
        where $\log_+(z)\coloneqq\max\{0,\log z\}$.
    \end{enumerate}
\end{corollary}

\begin{proof}
    By \cref{thm:Yau_Yau_Barron}, $\tilde u_j\in L^1(\R^d)$ and
    $\norm{\tilde{u}_j}_{\caB^\phi(\R^d)}\leq\Gamma_j$.
    In case (i), \cref{prop:nn_to_barron1} gives, for every positive integer $n$, a width-$n$ shallow cosine network $f_n$ satisfying
    \begin{equation*}
        \norm{\tilde{u}_j-f_n}_{H^k(\Omega)}
        \leq C_{\mathrm{alg}}\Gamma_j
        n^{-\frac{1}{2}-\frac{s-k}{d}}.
    \end{equation*}
    Choose
    \begin{equation*}
        n=\left\lceil
        \xk{\frac{C_{\mathrm{alg}}\Gamma_j}{\varepsilon}}^{\frac{2d}{d+2(s-k)}}
        \right\rceil.
    \end{equation*}
    In case (ii), \cref{prop:nn_to_barron2} yields a width-$n$ shallow cosine network $f_n$ satisfying
    \begin{equation*}
        \norm{\tilde{u}_j-f_n}_{H^k(\Omega)}
        \leq C_{\mathrm{exp}}\Gamma_j e^{-c'n^{\beta/d}}.
    \end{equation*}
    In this case, choose
    \begin{equation*}
        n=\max\dk{1,
        \left\lceil
        \xk{\frac{1}{c'}\log_+\xk{\frac{C_{\mathrm{exp}}\Gamma_j}{\varepsilon}}}^{\frac{d}{\beta}}
        \right\rceil}.
    \end{equation*}
    In both cases, the chosen width gives an error of at most $\varepsilon$,
    and \cref{thm:cosine_network_QTT_rank} bounds the QTT rank of $f_n$ by $2n$.
\end{proof}

Corollary~\ref{cor:Yau_Yau_QTT_rank} bounds the QTT ranks for approximation
in $H^k(\Omega)$. We now derive a rank bound for TT-SVD that guarantees a
prescribed root-mean-square error in the sampled values of $\tilde u_j$
on a fixed grid.

\begin{corollary}[TT-SVD on a fixed quantized grid]\label{cor:sampled-qtt}
Under the assumptions of Corollary~\ref{cor:Yau_Yau_QTT_rank}, choose an
integer $k>d/2$, with $k\le s$ in the algebraic case. Fix a grid from
Definition~\ref{def:qtt-grid} in $\overline\Omega=[0,1]^d$ with $D=dL\ge2$
binary modes and $M=2^D$ nodes. Let $A_j$ be the sample tensor of
$\tilde u_j$. For a target root-mean-square error $\eta>0$, let $r$ be the
applicable rank bound in Corollary~\ref{cor:Yau_Yau_QTT_rank} evaluated at
\[
  \varepsilon=\frac{\eta}{C_{\rm emb}(d,k,\Omega)\sqrt{D-1}},
\]
where $C_{\rm emb}$ is the norm of the Sobolev embedding from $H^k(\Omega)$
into $C(\overline\Omega)$. TT-SVD of $A_j$ with interface rank caps $r$
returns a tensor $B$ satisfying $M^{-1/2}\|A_j-B\|_F\le\eta$.
\end{corollary}
\begin{proof}
Sample the cosine approximant from Corollary~\ref{cor:Yau_Yau_QTT_rank}
on the same grid to obtain $A_{j,r}$. Each interface rank is at most $r$,
and Sobolev embedding gives
\[
 M^{-1/2}\|A_j-A_{j,r}\|_F
 \le \|\tilde u_j-\tilde u_{j,\varepsilon}\|_{L^\infty(\Omega)}
 \le C_{\rm emb}\varepsilon .
\]
The claim follows from TT-SVD quasi-optimality
\eqref{eq:TT_SVD_quasi_optimality} and the choice of $\varepsilon$.
\end{proof}

In Corollary~\ref{cor:sampled-qtt}, the embedding constant
$C_{\rm emb}(d,k,\Omega)$ may grow with $d$ and thus increase the rank
bound for a given $\eta$. By estimating the mean-square error directly
on the grid, Fourier sampling avoids both this constant and the condition
$k>d/2$, giving a bound quadratic in $\eta^{-1}$ even for $s=0$.

\begin{corollary}[Direct Fourier sampling]\label{cor:fourier-grid}
Under the assumptions of \cref{thm:Yau_Yau_Barron}, let $A_j$ be the
sample tensor of $\tilde u_j$ on any fixed grid of Definition~\ref{def:qtt-grid}
with $D=dL\ge2$ and $M=2^D$ nodes. For $\eta>0$ and $\Gamma_j$ from
\eqref{eq:Yau_Yau_Barron_bound}, TT-SVD of $A_j$ with rank caps
\[
 r=2\max\left\{1,\left\lceil
       \frac{(D-1)\Gamma_j^2}{\eta^2}
       \right\rceil\right\}
\]
returns a tensor $B$ satisfying $M^{-1/2}\|A_j-B\|_F\le\eta$.
\end{corollary}
\begin{proof}
Fix the observation path and set $f=\tilde u_j$. Since $\phi\ge1$,
$a=\|\widehat f\|_{L^1}\le\Gamma_j$. The case $a=0$ is immediate.
Otherwise, draw $\xi$ with density $|\widehat f|/a$ and set
\[
 Z_\xi(x)=a\cos\bigl(2\pi\xi\cdot x+\arg\widehat f(\xi)\bigr).
\]
Fourier inversion for real-valued $f$ gives $\E Z_\xi(x)=f(x)$,
and $|Z_\xi(x)|\le a$. For independent draws $\xi_1,\ldots,\xi_n$,
let $A_{j,n}$ be the tensor of values of
$n^{-1}\sum_{\ell=1}^n Z_{\xi_\ell}$ at the grid nodes $x_i$. Then
\[
 \frac1M\E\|A_j-A_{j,n}\|_F^2
 =\frac{1}{Mn}\sum_{i=1}^M\operatorname{Var}(Z_\xi(x_i))
 \le\frac{\Gamma_j^2}{n}.
\]
Thus some realization has root-mean-square error at most
$\Gamma_j/\sqrt n$ and interface ranks at most $2n$ by
\cref{thm:cosine_network_QTT_rank}. Taking $n=r/2$ and applying
\eqref{eq:TT_SVD_quasi_optimality} gives the claim.
\end{proof}

\paragraph{Dimension dependence.}
In Corollary~\ref{cor:fourier-grid}, only TT-SVD quasi-optimality
introduces the factor $D-1$. The algebraic bound
\eqref{eq:Yau_Yau_QTT_rank_algebraic} is polynomial in $d$ and
$\varepsilon^{-1}$ if $C_{\rm alg}(d,k,s)\Gamma_j$ grows at most
polynomially in $d$, since $2d/(d+2(s-k))\le2$. The stretched
exponential bound \eqref{eq:Yau_Yau_QTT_rank_exponential}
retains the power $d/\beta$ of the logarithm.
By \eqref{eq:Yau_Yau_Barron_bound}, uniform bounds on
$\|e^{F_d}\|_{\caB^\phi}$, $\|e^{-F_d}\sigma_{0,d}\|_{\caB^\phi}$,
$C_{1,d}$ and the observation factor suffice to bound $\Gamma_j$
uniformly in $d$.

For observation dimension $m$, Gaussian noise increments satisfy
$\E\|\Delta w_p\|_2\le\sqrt{\operatorname{tr}(S_m)\Delta t_p}$.
On a fixed partition, uniform bounds on $\operatorname{tr}(S_m)$,
$C_{2,m}$ and the Euclidean norm of the observation drift thus give,
by Gaussian concentration, uniform control of the observation factor
in expectation and with high probability.

\section{Spectral Barron regularity of the transformed FKE}
\label{sec:regularity}

Consider one propagation interval, with its initial time shifted to zero.
Under the assumptions of \cref{sec:result}, the density $U$ in
\eqref{eq:FKE_origin} satisfies
\[
 \partial_t U=\tfrac12\Delta U-\nabla\cdot(U\nabla F)
                  -\tfrac12 h^TS^{-1}h\,U.
\]
Writing $U=e^F u$ cancels the first-order terms in $u$. With
$g=e^{-F}U(\cdot,0)$ and
$V=\tfrac12(\Delta F+|\nabla F|^2+h^TS^{-1}h)$, we obtain
\begin{equation}\label{eq:FKE}
 \begin{cases}
  \partial_t u(x,t)-\tfrac12\Delta u(x,t)+V(x)u(x,t)=0,
     & (x,t)\in\R^d\times(0,T),\\
  u(x,0)=g(x), & x\in\R^d.
 \end{cases}
\end{equation}
We use the convolution argument of \citet{chen2023regularity} for
stationary Schr\"odinger equations to control multiplication by the
potential. We construct the mild solution by Volterra iteration and
bound its weighted Fourier norm at each observation time. Integrating
the heat multiplier in time then yields two additional spatial derivatives.

In this section we suppress $\R^d$ in the notation for function spaces
on the state space. A classical solution of \eqref{eq:FKE} belongs to
$C^{2,1}(\R^d\times(0,T))\cap C(\R^d\times[0,T])$ and satisfies the
equation and the initial condition pointwise.

\begin{theorem}\label{thm:regularity_barron}
Let $s\ge0$, $\alpha>0$, $V=\alpha+W$ with
$W\in\caB^{s+1}$, and $g\in\caB^s$.
There is a unique classical solution of \eqref{eq:FKE} in
$L^1(0,T;\caB^s)$. It satisfies
\[
 u\in C([0,T];\caB^s)\cap C((0,T];\caB^{s+2})
       \cap C^1((0,T);\caB^s)
\]
and
\[
 \|u\|_{L^1(0,T;\caB^{s+2})}
 \le C\|g\|_{\caB^s},
\]
where, with $b_s=\|W\|_{\caB^s}$, one may take
\[
 C=\frac{2}{\min\{\alpha,2\pi^2\}}
   \left(1+b_s\int_0^T e^{(b_s-\alpha)t}\,dt\right).
\]
\end{theorem}

The following estimate controls the propagation step in
\cref{thm:Yau_Yau_Barron} for either Fourier weight.
\begin{proposition}\label{prop:norm_estimate}
Let $u$ be the solution in \cref{thm:regularity_barron}.
If $W,g\in\caB^\phi$ for a weight in
\eqref{eq:barron_space_general}, then $u\in C([0,T];\caB^\phi)$ and
\begin{equation}\label{eq:propagation_bound}
 \|u(t)\|_{\caB^\phi}
 \le e^{(\|W\|_{\caB^\phi}-\alpha)t}\|g\|_{\caB^\phi},
 \qquad 0\le t\le T,
\end{equation}
where $u(t)=u(\cdot,t)$.
\end{proposition}

\paragraph{The mild equation and Volterra iteration.}
Let $E(t)$ denote the damped heat semigroup with Fourier multiplier
$e^{-t\lambda(\xi)}$, where $\lambda(\xi)=2\pi^2|\xi|^2+\alpha$.
The mild formulation of \eqref{eq:FKE} is
\begin{equation}\label{eq:integral_equation}
 u(t)=E(t)g-\int_0^t E(t-\tau)\bigl(Wu(\tau)\bigr)\,d\tau .
\end{equation}
When multiplication by $-W$ is bounded on the underlying space,
successive substitution in this Volterra integral equation gives the
Dyson--Phillips series for the perturbed semigroup applied to $g$
\citep[Theorem~3.5]{phillips1953perturbation}.
\citet[Eqs.~(3.3)--(3.8)]{kac1951connections} used the same heat-kernel
recursion for a bounded nonnegative potential in the study of Wiener
functionals.

\begin{lemma}\label{lem:multiple_estimate}
Let $X=\caB^r$ for any $r\ge0$, or $X=\caB_{\beta,c}$ for
$0<\beta<1$ and $c>0$. Denote the corresponding weight by $\phi$.
For $v,w\in X$ one has $\|vw\|_X\le\|v\|_X\|w\|_X$.
If $W,g\in X$, then \eqref{eq:integral_equation} has a unique solution
in $C([0,T];X)$, and this solution satisfies \eqref{eq:propagation_bound}.
\end{lemma}
\begin{proof}
Both weights satisfy $\phi(\xi+\zeta)\le\phi(\xi)\phi(\zeta)$.
For the stretched exponential weight this follows from
$(a+b)^\beta\le a^\beta+b^\beta$ for $a,b\ge0$.
Since $\widehat v,\widehat w\in L^1$, multiplying their inverse Fourier
integrals gives $\widehat{vw}=\widehat v*\widehat w$. Integrating the
convolution against $\phi$ yields the product estimate.

Dominated convergence gives strong continuity of $E(t)$ on $X$, and
$\|E(t)\|_{X\to X}\le e^{-\alpha t}$. Thus the operator
\[
 (Kv)(t)=-\int_0^t E(t-\tau)\bigl(Wv(\tau)\bigr)\,d\tau
\]
maps $C([0,T];X)$ into itself. Writing $b=\|W\|_X$, we obtain
\[
 \|(Kv)(t)\|_X\le b\int_0^t e^{-\alpha(t-\tau)}\|v(\tau)\|_X\,d\tau .
\]
Set $v_0(t)=E(t)g$. For $n\ge1$, the integration times in $(K^n v_0)(t)$ satisfy
$0<\tau_n<\cdots<\tau_1<t$. The damping factors multiply to
$e^{-\alpha t}$, and the volume of this simplex is $t^n/n!$. Thus
\[
 \|(K^n v_0)(t)\|_X
 \le e^{-\alpha t}\frac{(bt)^n}{n!}\|g\|_X,\qquad n\ge0 .
\]
Hence $\sum_{n\ge0}K^n v_0$ converges uniformly in $X$ on $[0,T]$.
Its sum solves \eqref{eq:integral_equation} and satisfies
\eqref{eq:propagation_bound} by the exponential series.
The difference $z$ of two solutions satisfies
$z=Kz$, so Gronwall's inequality gives $z=0$.
\end{proof}

\begin{proof}[Proof of \cref{thm:regularity_barron}]
By \cref{lem:multiple_estimate} with $X=\caB^s$, the mild equation has a
unique solution $u\in C([0,T];\caB^s)$ with $u(0)=g$. We prove the
integrated estimate and classical regularity for this solution, then
establish uniqueness separately among all classical solutions in
$L^1(0,T;\caB^s)$.

\emph{Integrated regularity.}
For each frequency, the time integral of $e^{-t\lambda(\xi)}$ over
$[0,\infty)$ equals $1/\lambda(\xi)$. Taking Fourier transforms in
\eqref{eq:integral_equation} and applying Tonelli's theorem to the
absolute values, we obtain, for almost every $\xi$,
\[
 \int_0^T|\widehat u(\xi,t)|\,dt
 \le \frac{1}{\lambda(\xi)}
 \left(|\widehat g(\xi)|+\int_0^T|\widehat{Wu}(\xi,\tau)|\,d\tau\right).
\]
Since $(1+|\xi|)^2/\lambda(\xi)\le C_\alpha
:=2/\min\{\alpha,2\pi^2\}$, multiplication by $(1+|\xi|)^{s+2}$ and
integration in $\xi$ yield
\[
 \begin{aligned}
 \|u\|_{L^1(0,T;\caB^{s+2})}
 &\le C_\alpha\left(\|g\|_{\caB^s}
           +b_s\int_0^T\|u(t)\|_{\caB^s}\,dt\right)\\
 &\le C_\alpha\left(1+b_s\int_0^T e^{(b_s-\alpha)t}\,dt\right)
           \|g\|_{\caB^s}.
 \end{aligned}
\]
The last step uses the mild solution bound in \cref{lem:multiple_estimate}.

\emph{Classical regularity for positive times.}
For any $r\ge0$ and $0<t\le T$, the multiplier bound
$\sup_\xi(1+|\xi|)e^{-t\lambda(\xi)}\le C_T t^{-1/2}$ gives
\[
 \|E(t)v\|_{\caB^{r+1}}\le C_T t^{-1/2}\|v\|_{\caB^r}.
\]
Consequently, for $q\in C([a,T];\caB^r)$, the function
$\int_a^t E(t-\tau)q(\tau)\,d\tau$ is continuous in $\caB^{r+1}$ on
$[a,T]$. To see this, set $\rho=t-\tau$ and extend the integrand by
zero for $\rho>t-a$. Its norm in $\caB^{r+1}$ is bounded by
$C_T\rho^{-1/2}\sup_\tau\|q(\tau)\|_{\caB^r}$, so dominated convergence
applies. Also $E(t-a)v$ is continuous in $\caB^{r+1}$ for $t>a$ when
$v\in\caB^r$.

First take $a=0$, $r=s$, and $q=Wu$ in this argument. It follows that
$u\in C((0,T];\caB^{s+1})$. For any $0<a<T$, the product estimate now
gives $Wu\in C([a,T];\caB^{s+1})$. The semigroup law yields
\begin{equation}\label{eq:restart_fke}
 u(t)=E(t-a)u(a)-\int_a^t E(t-\tau)\bigl(Wu(\tau)\bigr)\,d\tau,
 \qquad a\le t\le T .
\end{equation}
Applying the same argument with $r=s+1$ and allowing $a$ to approach
zero gives $u\in C((0,T];\caB^{s+2})$.

Set $A=\tfrac12\Delta-\alpha$. For $v\in\caB^{s+2}$ the multiplier
identity $e^{-h\lambda}-1=-\int_0^h\lambda e^{-\rho\lambda}\,d\rho$
gives $E(h)v-v=\int_0^h E(\rho)Av\,d\rho$ in $\caB^s$.
Substituting this identity into the difference quotient from
\eqref{eq:restart_fke} gives, for $a>0$ and $0<h\le T-a$,
\[
 \frac{u(a+h)-u(a)}{h}
 =\frac1h\int_0^h
 \bigl[E(\rho)Au(a)-E(h-\rho)\bigl(Wu(a+\rho)\bigr)\bigr]\,d\rho .
\]
For fixed $t\in(0,T)$, take $a=t$ and $a=t-h$ in turn.
As $h\downarrow0$, both difference quotients converge in $\caB^s$ to
$Au(t)-Wu(t)$ by strong continuity of $E$ and continuity of $Au$ and $Wu$.
Thus $u\in C^1((0,T);\caB^s)$. By \cref{lem:regularity_Barron} the
spatial derivatives through order two and the time derivative are
jointly continuous for positive times, and $u(t)\to g$ uniformly as
$t\downarrow0$. This proves that $u$ is a classical solution.

\emph{Uniqueness in the stated class.}
Let $z$ be the difference of two classical solutions in
$L^1(0,T;\caB^s)$. Then $z(\cdot,0)=0$ and
$\int_0^T\|z(\tau)\|_\infty\,d\tau<\infty$ by
\cref{lem:regularity_Barron}. Fix $0<t<T$ and
$\psi\in C_c^\infty(\R^d)$. The function $p(\tau)=E(t-\tau)\psi$
satisfies $\partial_\tau p=-Ap$. Let $\chi_R(x)=\chi(x/R)$, where
$\chi\in C_c^\infty(\R^d)$ equals one on the unit ball. Testing
$\partial_\tau z=Az-Wz$ against $\chi_R p$ and integrating by parts
gives
\[
 \begin{aligned}
 \int_{\R^d} z(x,t)\chi_R(x)\psi(x)\,dx
 &= -\int_0^t\!\int_{\R^d} Wz\chi_R p\,dx\,d\tau\\
 &\quad+\int_0^t\!\int_{\R^d}z
 \bigl(\nabla\chi_R\cdot\nabla p+\tfrac12 p\Delta\chi_R\bigr)\,dx\,d\tau .
 \end{aligned}
\]
One may first integrate from $\delta>0$ and then let $\delta\downarrow0$
since $z$ tends to zero uniformly on the support of $\chi_R$.
The damped heat kernel has mass at most one, so
$\|p(\tau)\|_{L^1}\le\|\psi\|_{L^1}$ and
$\|\nabla p(\tau)\|_{L^1}\le\|\nabla\psi\|_{L^1}$.
The last integral is therefore bounded in absolute value by
\[
 C_\chi\left(R^{-1}\|\nabla\psi\|_{L^1}+R^{-2}\|\psi\|_{L^1}\right)
 \int_0^t\|z(\tau)\|_\infty\,d\tau .
\]
Since $W$ is bounded and $\|z(\tau)\|_\infty$ is integrable in time,
dominated convergence in the potential term as $R\to\infty$ gives
\[
 \left|\int_{\R^d}z(x,t)\psi(x)\,dx\right|
 \le \|\psi\|_{L^1}\|W\|_\infty\int_0^t\|z(\tau)\|_\infty\,d\tau .
\]
Take a smooth approximate identity of unit mass centered at $x$.
Continuity of $z(\cdot,t)$ and the supremum over $x$ then give
\[
 \|z(t)\|_\infty\le\|W\|_\infty\int_0^t\|z(\tau)\|_\infty\,d\tau .
\]
Gronwall's inequality gives $z=0$ on
$\R^d\times(0,T)$, and continuity gives equality at the endpoints.
\end{proof}

\begin{proof}[Proof of \cref{prop:norm_estimate}]
Apply \cref{lem:multiple_estimate} in $\caB^\phi$. The resulting mild
solution and the one constructed in \cref{thm:regularity_barron} both
belong to $C([0,T];\caB^0)$ since both weights are at least one.
Uniqueness in \cref{lem:multiple_estimate} with weight one identifies
these solutions, so \eqref{eq:propagation_bound} holds for the classical
solution.
\end{proof}

\section{QTT Rank Estimate for the Yau--Yau Filter}
  \label{sec:QTT_rank}
We first isolate the effect of a single observation update on the weighted Barron norm. This estimate will then be combined with the FKE propagation bound.
\begin{lemma}
\label{lem:QTT_rank_exponential_transformation}
    Fix a weight $\phi$ from \eqref{eq:barron_space_general} and set
    $X=\caB^\phi(\R^d)$. Suppose that $u_0\in X$ and
    $S^{-1}h=\alpha'+\tilde h$, where $\alpha'\in\R^m$ is constant
    and $\tilde h_i\in X$ for $1\le i\le m$. For every $\mu\in\R^m$,
    the function $u_\mu(x)=e^{h(x)^TS^{-1}\mu}u_0(x)$ belongs to $X$ and
    satisfies
    \[
        \|u_\mu\|_X\le e^{C_2\|\mu\|_2}\|u_0\|_X,\qquad
        C_2=\|\alpha'\|_2+\left(\sum_{i=1}^m\|\tilde h_i\|_X^2\right)^{1/2}.
    \]
\end{lemma}
\begin{proof}
    Set $q=\sum_{i=1}^m\mu_i\tilde h_i$. By \cref{lem:multiple_estimate},
    $\|q^n u_0\|_X\le\|q\|_X^n\|u_0\|_X$ for $n\ge1$. Hence the series
    \[
        e^{\alpha'\cdot\mu}\left(u_0+\sum_{n=1}^\infty
        \frac{q^n u_0}{n!}\right)
    \]
    converges absolutely in $X$. Since $\|v\|_\infty\le\|v\|_X$, its sum
    agrees pointwise with $u_\mu$. Consequently,
    \[
        \|u_\mu\|_X\le e^{\alpha'\cdot\mu+\|q\|_X}\|u_0\|_X .
    \]
    The claim follows from Cauchy--Schwarz, since
    \[
        \alpha'\cdot\mu+\|q\|_X
        \le \|\alpha'\|_2\|\mu\|_2+\sum_{i=1}^m|\mu_i|\|\tilde h_i\|_X
        \le C_2\|\mu\|_2 .
    \]
\end{proof}

\begin{proof}[Proof of \cref{thm:Yau_Yau_Barron}]
    For $p=0,\dots,j-1$, set
    \begin{equation*}
        \Delta t_p\coloneqq t_{p+1}-t_p,
        \qquad
        \Delta y_p\coloneqq y_{t_{p+1}}-y_{t_p}.
    \end{equation*}
    For either weight, $\caB^\phi\subseteq\caB^s$ since
    $(1+|\xi|)^s/\phi(\xi)$ is bounded. We have
    $\tilde v_0=g_0\in\caB^\phi$. Suppose inductively that
    $\tilde v_p\in\caB^\phi$.
    The definition of $\mathcal T$ in \cref{sec:result} gives
    \[
        v_{p+1}^-\coloneqq e^{-F}u_{p+1}^-
        =e^{-F}\mathcal T(e^F\tilde v_p,t_p,\Delta t_p)
        =P_{\Delta t_p}^V\tilde v_p .
    \]
    Thus $v_{p+1}^-\in\caB^\phi$ by \cref{prop:norm_estimate}, with
    \[
        \|v_{p+1}^-\|_{\caB^\phi}
        \le e^{C_1\Delta t_p}\|\tilde v_p\|_{\caB^\phi}.
    \]
    Since the observation update commutes with multiplication by $e^{-F}$,
    \[
        \tilde v_{p+1}=e^{-F}u_{p+1}^+
        =\exp\!\bigl(h^TS^{-1}\Delta y_p\bigr)v_{p+1}^- .
    \]
    Applying \cref{lem:QTT_rank_exponential_transformation} with
    $\mu=\Delta y_p$ yields $\tilde v_{p+1}\in\caB^\phi$ and
    \[
        \|\tilde v_{p+1}\|_{\caB^\phi}
        \le e^{C_2\|\Delta y_p\|_2}\|v_{p+1}^-\|_{\caB^\phi}.
    \]
    Combining the two bounds gives
    \begin{equation*}
        \norm{\tilde{v}_{p+1}}_{\caB^\phi(\R^d)}
        \leq
        \exp\xk{C_1\Delta t_p+C_2\norm{\Delta y_p}_2}
        \norm{\tilde{v}_p}_{\caB^\phi(\R^d)}.
    \end{equation*}
    Iterating and using $\sum_{p=0}^{j-1}\Delta t_p=t_j$, we obtain
    \begin{equation*}
        \norm{\tilde{v}_j}_{\caB^\phi(\R^d)}
        \leq
        \exp\xk{C_1t_j+C_2\sum_{p=0}^{j-1}\norm{y_{t_{p+1}}-y_{t_p}}_2}
        \norm{g_0}_{\caB^\phi(\R^d)}.
    \end{equation*}
    Since $\tilde u_j=e^F\tilde v_j$, $e^F\in L^1(\R^d)$, and $\phi\ge1$,
    Fourier inversion gives
    \[
        \|\tilde u_j\|_{L^1(\R^d)}
        \le \|e^F\|_{L^1(\R^d)}\|\tilde v_j\|_{L^\infty(\R^d)}
        \le \|e^F\|_{L^1(\R^d)}\|\tilde v_j\|_{\caB^\phi(\R^d)}<\infty .
    \]
    Finally, the product estimate in \cref{lem:multiple_estimate} gives
    \begin{equation*}
        \norm{\tilde{u}_j}_{\caB^\phi(\R^d)}
        \leq \norm{e^F}_{\caB^\phi(\R^d)}
        \norm{\tilde{v}_j}_{\caB^\phi(\R^d)},
    \end{equation*}
    which proves the claimed estimate.
\end{proof}

\section{Numerical Experiments}\label{sec:numerical}
  This section reports ranks of compressed density snapshots and filtering errors under two nonlinear observation models.
We implemented the filter in MATLAB using TT-Toolbox 2.2.2 and generated
the figures in MATLAB. We first consider the cubic sensor problem. For each $d\in\{1,\ldots,6\}$, we use
\[
 dX_t=AX_t\,dt+dV_t,\qquad dY_t=h(X_t)\,dt+dW_t,\qquad
 h_i(x)=0.5x_i^3\quad(1\leq i\leq d),
\]
where $V$ and $W$ are independent $d$-dimensional standard Brownian motions,
$X_0=Y_0=0$, $A_{ii}=-0.5$, and $A_{i,i+1}=A_{i+1,i}=0.05$ for $i<d$.
All other entries vanish. The symmetric matrix gives $f(x)=\nabla F(x)$
with $F(x)=x^TAx/2$. Both the process- and observation-noise
covariance rates are identity matrices. The simulation runs until $T=10$
with observations every $\Delta T=0.1$. We generate the reference state
and observation increments using the Euler--Maruyama method with a step
size of $10^{-3}$.

The filter uses a uniform tensor-product grid on $[-3,3]^d$, with $N=32=2^5$
interior nodes in every coordinate.  Its initial unnormalized density is
$\exp(-10\sum_{i=1}^d x_i^4)$.  On each observation interval the frozen
FKE evolution is advanced by 200 explicit steps of size
$5\times10^{-4}$, followed by the multiplicative update
$u\leftarrow\exp(\sum_i h_i\Delta Y_i)u$.  All tensor construction and
rounding tolerances are $10^{-5}$.  The estimate $\widehat x(t)$ is the first discrete moment divided by the total discrete mass.

\begin{figure}[!htbp]
  \centering
  \includegraphics[width=\textwidth]{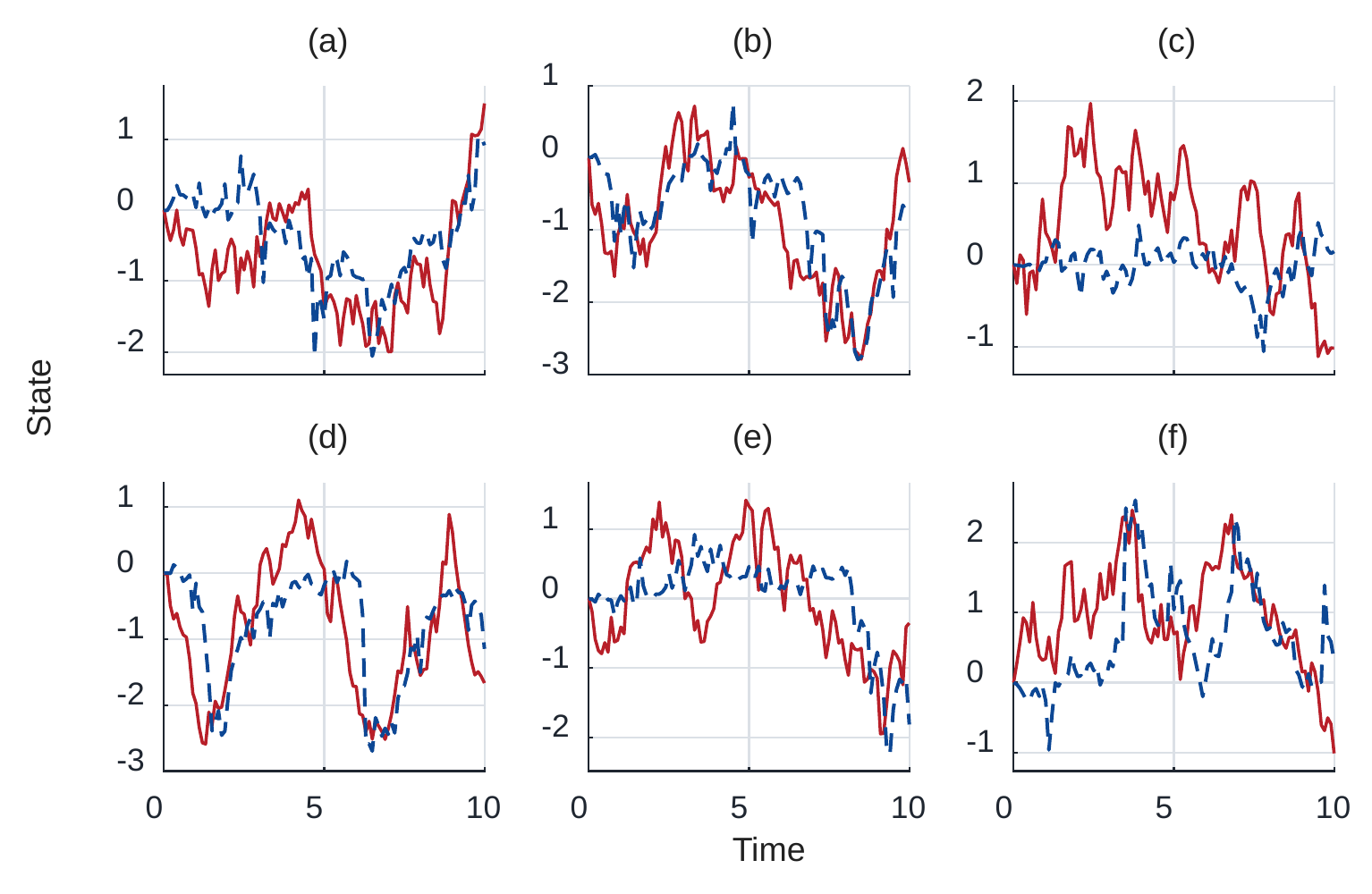}
  \caption{Six-dimensional filtering with $h_i(x)=0.5x_i^3$.
  Panels (a)--(f) show the simulated state (solid) and the Yau--Yau
  estimate (dashed) for coordinates $x_1$ through $x_6$, respectively}
  \label{fig:cubic-d6-trajectory}
\end{figure}

To compare results across dimensions, we report the per-coordinate
root-mean-square error (RMSE) over the trajectory,
\[
 \operatorname{RMSE}_{\rm coord}=
 \left[\frac{1}{101}\sum_{n=0}^{100}\frac{\|\widehat x(t_n)-X(t_n)\|_2^2}{d}\right]^{1/2},
 \qquad t_n=0.1n .
\]
This removes the unavoidable $\sqrt d$ growth of an unnormalized Euclidean
state error when the coordinate error is unchanged.  At each of the 101 snapshots, including the initial density, we round a copy
of the QTT density at relative tolerance $10^{-5}$ and record the largest
interface rank of the rounded copy. At observation times this measurement
follows the likelihood update. The filter continues from the original
updated tensor. We check the relative Frobenius error of each rounded
copy against the same snapshot. Table~\ref{tab:kvif-cubic-sweep} reports the
peak of these ranks over time and the per-coordinate trajectory RMSE.
Figure~\ref{fig:cubic-d6-trajectory} illustrates a six-dimensional run
with per-coordinate RMSE $\CubicExampleRMSE$. Its peak compressed rank
of $\CubicExampleRank$ matches the mean for $d=6$ in Table~\ref{tab:kvif-cubic-sweep}.

\begin{table}[!htbp]\centering\small
\caption{Results by dimension for $h_i(x)=0.5x_i^3$. Entries are means
across ten random seeds, with 95\% confidence intervals based on
Student's $t$-distribution. The peak compressed rank is the largest
interface rank of the rounded snapshots along each trajectory.}\label{tab:kvif-cubic-sweep}
\begin{tabular}{rcc}\hline
$d$ & coord. RMSE & peak compressed rank \\ \hline
1 & 0.7093 [0.6178, 0.8008] & 4.0 [4.0, 4.0] \\
2 & 0.7473 [0.6990, 0.7957] & 8.0 [8.0, 8.0] \\
3 & 0.7547 [0.7106, 0.7988] & 12.5 [11.8, 13.2] \\
4 & 0.7494 [0.6923, 0.8065] & 15.9 [14.9, 16.9] \\
5 & 0.7764 [0.7500, 0.8029] & 19.2 [17.6, 20.8] \\
6 & 0.7593 [0.7332, 0.7855] & 21.0 [19.0, 23.0] \\
\hline\end{tabular}\end{table}

\begin{figure}[!htbp]
  \centering
  \includegraphics[width=\textwidth]{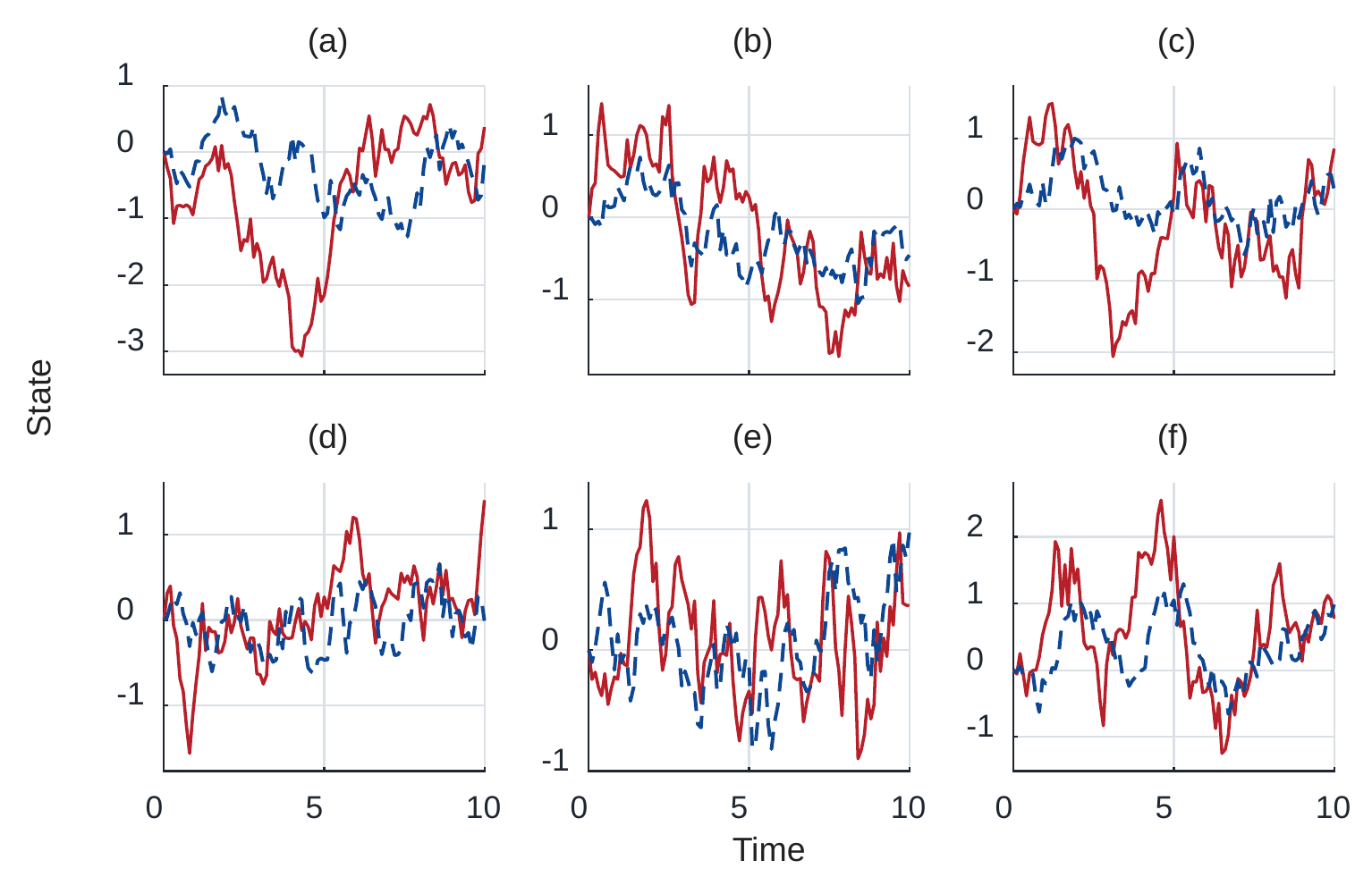}
  \caption{Six-dimensional filtering with $h_i(x)=x_i+\sin(x_{i+1})$.
  Panels (a)--(f) show the simulated state (solid) and the Yau--Yau
  estimate (dashed) for coordinates $x_1$ through $x_6$, respectively}
  \label{fig:coupled-d6-trajectory}
\end{figure}

We repeat the experiment, changing only the observation function to
\[
 h_i(x)=x_i+\sin(x_{i+1}),\qquad 1\leq i\leq d,
 \qquad x_{d+1}=x_1 .
\]
The per-coordinate RMSE and peak compressed rank are reported in
Table~\ref{tab:kvif-coupled-sweep}. Figure~\ref{fig:coupled-d6-trajectory}
shows a representative trajectory for the six-dimensional model.

For this trajectory, the per-coordinate RMSE is $\CoupledExampleRMSE$
and the peak compressed rank is $\CoupledExampleRank$.

\begin{table}[!htbp]\centering\small
\caption{Results by dimension for $h_i(x)=x_i+\sin(x_{i+1})$. Entries are
means across ten random seeds, with 95\% confidence intervals based on
Student's $t$-distribution. The peak compressed rank is the largest
interface rank of the rounded snapshots along each trajectory.}\label{tab:kvif-coupled-sweep}
\begin{tabular}{rcc}\hline
$d$ & coord. RMSE & peak compressed rank \\ \hline
1 & 0.6190 [0.5171, 0.7209] & 4.0 [4.0, 4.0] \\
2 & 0.7867 [0.6880, 0.8854] & 8.1 [7.9, 8.3] \\
3 & 0.7529 [0.6807, 0.8251] & 17.4 [17.0, 17.8] \\
4 & 0.7486 [0.6874, 0.8098] & 25.5 [25.0, 26.0] \\
5 & 0.7656 [0.7257, 0.8055] & 30.7 [29.4, 32.0] \\
6 & 0.7535 [0.7282, 0.7789] & 33.7 [31.8, 35.6] \\
\hline\end{tabular}\end{table}

\section{Conclusion}\label{sec:conclusion}
  This work develops a QTT-rank analysis for the unnormalized
densities generated by the Yau--Yau filtering recursion.  By controlling spectral Barron norms through both FKE propagation and observation
updates, and then combining cosine-network approximation with low-rank QTT
representations, we obtain explicit rank bounds at a prescribed accuracy.
Numerical experiments complement the
analysis and show how the ranks attained after compression vary across
the two observation models and the tested state dimensions.

For time-independent coefficients on $\R^d$ and a fixed observation
partition, our rank bounds cover Sobolev approximation of the continuous
densities and TT-SVD approximation of their samples on any fixed grid.
An error and complexity analysis of the fully discrete TT/QTT Yau--Yau
filter should quantify errors from domain truncation and discretization
in space and time, assess stability under repeated tensor rounding,
and bound the QTT ranks of the FKE propagation matrix. Future work could
extend the Barron estimates to bounded domains with prescribed boundary
data and to models with time-dependent coefficients or non-gradient
drift. It remains open whether sparse coupling improves the dependence
on dimension and whether the bounds can be uniform under refinement of
the observation partition. Studies of grid refinement and implicit or
adaptive QTT time stepping on higher-dimensional benchmarks could
clarify when low ranks reduce memory use and runtime.

\backmatter
\section*{Statements and Declarations}
\noindent\textbf{Funding statement}\quad
Zhiwen Zhang was supported by the National Natural Science
Foundation of China (Project 92470103), the Research Grants Council of
Hong Kong (Project 17304324) and the Seed Funding Programme for Basic
Research of The University of Hong Kong.
Zuoqiang Shi was supported by the Beijing Natural Science Foundation
(Project Z260001) and the National Natural Science Foundation of China
(Project 12671475).

\medskip
\noindent\textbf{Conflict of interest}\quad
The authors declared that they have no conflict of interest.

\medskip
\noindent\textbf{Author Contributions}\quad
Weiye Gan: theoretical derivation, methodology, numerical experiments,
and writing original draft preparation. Zuoqiang Shi: conceptualization,
methodology, review, and editing of writing. Zhiwen Zhang:
conceptualization, methodology, review, and editing of writing.

\medskip
\noindent\textbf{Acknowledgements}\quad
Not applicable.

\makeatletter
\if@filesw\immediate\write\@auxout{\string\citation{snNameYear}}\fi
\makeatother
\bibliography{references}

\end{document}